\documentclass[11pt]{article}
\usepackage[T1]{fontenc}
\usepackage[utf8]{inputenc}
\usepackage{lmodern}
\usepackage[a4paper,margin=1.15in]{geometry}
\usepackage{amsmath,amssymb,amsthm,mathtools,stmaryrd}
\usepackage{tikz-cd}
\usepackage{booktabs}
\usepackage{enumitem}
\usepackage[colorlinks=true,linkcolor=blue!50!black,citecolor=blue!50!black,urlcolor=blue!50!black]{hyperref}

\theoremstyle{plain}
\newtheorem{theorem}{Theorem}[section]
\newtheorem{proposition}[theorem]{Proposition}
\newtheorem{lemma}[theorem]{Lemma}
\newtheorem{corollary}[theorem]{Corollary}
\theoremstyle{definition}
\newtheorem{definition}[theorem]{Definition}
\newtheorem{example}[theorem]{Example}
\newtheorem{question}[theorem]{Question}
\theoremstyle{remark}
\newtheorem{remark}[theorem]{Remark}

\newcommand{\Type}{\mathsf{Type}}
\newcommand{\El}{\mathsf{El}}
\newcommand{\Rezk}{\mathsf{Rezk}}
\newcommand{\Cart}{\mathsf{Cart}}
\newcommand{\Code}{\mathsf{Code}}
\newcommand{\im}{\mathsf{im}}
\newcommand{\fib}{\mathsf{fib}}
\newcommand{\Ptd}{\mathsf{Ptd}}
\newcommand{\PtdNC}{\mathsf{Ptd}^{\mathsf{nc}}}
\newcommand{\List}{\mathsf{List}}
\newcommand{\Fin}{\mathsf{Fin}}
\newcommand{\base}{\mathsf{base}}
\newcommand{\Sone}{S^{1}}
\newcommand{\isContr}{\mathsf{isContr}}

\newcommand{\trunc}[1]{\lVert #1\rVert}
\newcommand{\ext}[1]{\llbracket #1\rrbracket}
\newcommand{\tri}{\triangleleft}
\newcommand{\upup}{\upuparrows}
\newcommand{\yon}{\mathsf{y}}

\newcommand{\Unit}{\mathbf{1}}

\title{When is the Rezk completion of a polynomial\\ closed under $\Sigma$ and $\Pi$?}
\author{Eric Makoto Schmid Jr.}
\date{December 2026}

\begin{document}
\maketitle

\begin{abstract}
Aberl\'e and Spivak axiomatise models of dependent type theory as
\emph{polynomial universes}: univalent polynomials in homotopy type theory
equipped with cartesian lenses expressing closure under type formers. Every
polynomial has a universal univalent quotient, its Rezk completion, and they
leave open which conditions on a non-univalent polynomial guarantee that its
completion is again closed under $\Sigma$ or $\Pi$. We answer this as follows.
(1) The completion of $u$ is closed under a dependent type former $F$ exactly
when the image of $u$ in the universe is closed under $F$. (2) A sufficient
condition is that $u$ is merely closed under $F$ and that the fibres of $u$
are projective with respect to the unit of the completion, a choice principle
that holds automatically for univalent polynomials and for polynomials with
finite fibres. (3) The condition cannot be dropped: we exhibit a polynomial
with $\Sigma$- and $\Pi$-structures whose completion has no $\Pi$-structure,
and a polynomial with a $\Sigma$-structure whose completion has no
$\Sigma$-structure. Both counterexamples are theorems of plain homotopy type
theory with a circle; no choice-violating model is required. Projectivity is
not necessary.
\end{abstract}

\section{Introduction}

Awodey's natural models \cite{Awodey18} present the semantics of dependent
type theory through a single map $u\colon \dot U\to U$ and its polynomial
endofunctor; Awodey and Newstead \cite{AwodeyNewstead} showed that a unit type
and $\Sigma$-types make this polynomial a (pseudo)monad and that $\Pi$-types
make it a (pseudo)algebra, in the framework of polynomial functors of Gambino
and Kock \cite{GambinoKock}. Aberl\'e and Spivak \cite{AberleSpivak} carry out
this programme inside homotopy type theory (HoTT), where a polynomial is simply
a type $U$ with a family $\El\colon U\to\Type$. Their key observation is that
if the polynomial is \emph{univalent}, then cartesian lenses into it are
unique, so that the monad laws, and a distributive law arising from
$\Pi$-types, hold automatically as soon as the structure maps exist.

Most polynomials one writes down are not univalent. The polynomial
$\List=(\mathbb N,\Fin)$ is the standard example: it carries $\Sigma$- and
$\Pi$-structures given by sums and products of natural numbers, but
$\Fin(n)$ has $n!$ automorphisms while $n=n$ has one proof. Aberl\'e and
Spivak repair this with the \emph{Rezk completion}
$u\to\Rezk(u)$, the universal cartesian lens from $u$ into a univalent
polynomial, and note that $\Rezk(\List)$ is the universe of finite sets. They
then remark that the question of which structure on a non-univalent polynomial
guarantees that its Rezk completion is closed under $\Sigma$ or $\Pi$ is
beyond the scope of their paper \cite[\S5.2]{AberleSpivak}. This note is about
that question.

\subsection*{Results}
Let $u=(U,\El)$ be a polynomial and let $F$ be a dependent type former, that
is, an operation taking a type $A$ and a family $B\colon A\to\Type$ to a type
$F(A,B)$; the cases of interest are $F=\Sigma$ and $F=\Pi$, but nothing
depends on this. Write $X\in\im(u)$ when $X$ is merely equal to some $\El(a)$.

\begin{itemize}[leftmargin=2em]
\item \textbf{Characterisation} (Theorem~\ref{thm:char}). $\Rezk(u)$ has an
$F$-structure if and only if $\im(u)$ is closed under $F$: whenever $a:U$ and
$Y\colon\El(a)\to\Type$ has all $Y(x)\in\im(u)$, also
$F(\El(a),Y)\in\im(u)$.
\item \textbf{Sufficient condition} (Theorem~\ref{thm:suff}). If $u$ is merely
closed under $F$ and the fibres of $u$ are \emph{projective}
(Definition~\ref{def:proj}), then $\Rezk(u)$ has an $F$-structure. Fibres are
projective when $u$ is univalent and when all fibres of $u$ are finite sets
(Corollary~\ref{cor:finite}); the latter recovers the closure of finite sets
under $\Sigma$ and $\Pi$ from the arithmetic of $\List$.
\item \textbf{Counterexamples} (Theorems~\ref{thm:ptd} and~\ref{thm:ptdnc}).
The polynomial $\Ptd$ of pointed types has unit, $\Sigma$- and
$\Pi$-structures, but $\Rezk(\Ptd)$, the universe of inhabited types, has no
$\Pi$-structure. The polynomial $\PtdNC$ of pointed non-contractible types has
a $\Sigma$-structure, but $\Rezk(\PtdNC)$ has none. In both cases the
obstruction is the based path fibration of the circle, a family of merely
inhabited types with no section.
\item \textbf{Projectivity is not necessary} (Theorem~\ref{thm:ptd}). The
fibres of $\Ptd$ are not projective, yet $\Rezk(\Ptd)$ has a
$\Sigma$-structure.
\end{itemize}

\subsection*{Related work}
The Rezk completion of a category in univalent foundations is due to Ahrens,
Kapulkin and Shulman \cite{AKS}. Univalent completions of type families, as
image factorisations through a universe, are studied by Cavallo and Coquand
\cite{CavalloCoquand} in connection with Rijke's replacement principle
\cite{RijkeJoin}; they are not concerned with closure of the completion under
type formers. We are not aware of a previous treatment of the question
answered here.

\section{Polynomials, cartesian lenses, univalence}

We work in homotopy type theory with a hierarchy of univalent universes
$\Type_\kappa$, function extensionality and propositional truncation
$\trunc{-}$. Universe levels are mostly left implicit.

\begin{definition}
A \emph{polynomial} $p=(A,B)$ consists of a type $A$ of \emph{positions} and a
family $B\colon A\to\Type_\kappa$ of \emph{directions}. Its \emph{extension} is
the functor $\ext{p}(X)=\sum_{a:A}(B(a)\to X)$.
A \emph{cartesian lens} from $p=(A,B)$ to $q=(C,D)$ is a map
$f\colon A\to C$ together with equivalences
$f^\sharp_a\colon D(f(a))\simeq B(a)$ for all $a:A$. We write $\Cart(p,q)$ for
the type of cartesian lenses; they compose, and identities are cartesian.
\end{definition}

The universes of $p$ and $q$ may differ. For a polynomial $q=(C,D)$ and a type
$X$ at any level, let
\[
  \Code_q(X)\;=\;\sum_{c:C}\,\bigl(D(c)\simeq X\bigr)
\]
be the type of \emph{$q$-codes} for $X$. Distributing $\Pi$ over $\Sigma$ gives
\begin{equation}\label{eq:codes}
  \Cart(p,q)\;\simeq\;\prod_{a:A}\Code_q(B(a)).
\end{equation}

\begin{definition}
For polynomials $p=(A,B)$ and $q=(C,D)$ the polynomials $p\tri q$ and
$p\upup q$ both have positions $\ext{p}(C)$, with directions
\[
  (p\tri q)(a,f)=\sum_{b:B(a)}D(f(b)),\qquad
  (p\upup q)(a,f)=\prod_{b:B(a)}D(f(b)).
\]
Let $\yon=(\Unit,\lambda\_.\Unit)$. A \emph{unit structure},
\emph{$\Sigma$-structure}, \emph{$\Pi$-structure} on $u$ is a cartesian lens
$\yon\to u$, $u\tri u\to u$, $u\upup u\to u$ respectively
\cite{AberleSpivak}.
\end{definition}

\begin{definition}\label{def:univalent}
A polynomial $u=(U,\El)$ is \emph{univalent} if $\El\colon U\to\Type_\kappa$
has propositional fibres, that is, if $\El$ is an embedding.
\end{definition}

Aberl\'e and Spivak define $u$ to be univalent when it is subterminal for
cartesian lenses. The two definitions agree:

\begin{proposition}\label{prop:subterminal}
Let $u=(U,\El)$ be a polynomial.
\begin{enumerate}[label=(\roman*)]
\item If $u$ is univalent then $\Code_u(X)$ is a proposition for every type
$X$ at every level, and hence $\Cart(p,u)$ is a proposition for every
polynomial $p$.
\item If $\Cart(p,u)$ is a proposition for every polynomial $p$, then $u$ is
univalent.
\end{enumerate}
\end{proposition}
\begin{proof}
(i) It suffices to show that $\Code_u(X)$ is a proposition whenever it is
inhabited. Given $(a_0,e_0)$, composition with $e_0$ and the univalence axiom
give $\Code_u(X)\simeq\sum_{a:U}(\El(a)\simeq\El(a_0))\simeq
\fib_{\El}(\El(a_0))$, a proposition by assumption. The second claim follows
from \eqref{eq:codes}.

(ii) Fix $X$, let $P=\fib_\El(X)$ and let $p_X=(P,\lambda\_.X)$. Each $z:P$
determines a constant cartesian lens $c_z\colon p_X\to u$, and each lens
$l\colon p_X\to u$ and $w:P$ determine a point $l[w]:P$, with $c_z[w]=z$. If
$x,y:P$ then $c_x=c_y$ by hypothesis, so $x=c_x[x]=c_y[x]=y$.
\end{proof}

\section{The Rezk completion}

\begin{definition}
For a polynomial $u=(U,\El)$ with $\El\colon U\to\Type_\kappa$ and a type
$X:\Type_\kappa$ write
\[
   X\in\im(u)\;:\equiv\;\trunc{\fib_\El(X)}\;=\;\Bigl\lVert\sum_{a:U}\El(a)=X\Bigr\rVert .
\]
The \emph{Rezk completion} of $u$ is the polynomial
\[
  \Rezk(u)=\Bigl(\,\overline U,\ \mathrm{pr}_1\Bigr),\qquad
  \overline U=\sum_{X:\Type_\kappa}X\in\im(u),
\]
with unit $\eta\colon u\to\Rezk(u)$ given by $\eta(a)=(\El(a),|a,\mathsf{refl}|)$ and
identities on directions.
\end{definition}

This is the image factorisation of the classifying lens $u\to(\Type_\kappa,\mathsf{id})$,
which is how the completion is introduced in \cite[\S5.2]{AberleSpivak}; compare
\cite[Prop.~14]{CavalloCoquand}. The type $\overline U$ lives one universe
above $\kappa$; it is equivalent to a smaller type by the join construction
\cite{RijkeJoin}, but we shall not need this.

\begin{proposition}\label{prop:rezk}
$\Rezk(u)$ is univalent, and for every univalent polynomial $v$ (at any
levels) precomposition with $\eta$ is an equivalence of propositions
$\Cart(\Rezk(u),v)\simeq\Cart(u,v)$. Consequently $\Rezk$ is functorial for
cartesian lenses, and $\Rezk(u)\to u$ exists when $u$ is univalent.
\end{proposition}
\begin{proof}
The first projection out of a subtype is an embedding. Given
$(f,f^\sharp)\colon u\to v$ and $(X,t):\overline U$ we need a point of
$\Code_v(X)$, which is a proposition by
Proposition~\ref{prop:subterminal}; so we may eliminate $t$ and, from
$e\colon\El(a)=X$, return $f(a)$ with the composite
$D(f(a))\simeq\El(a)\simeq X$.
\end{proof}

A structure given by a cartesian lens out of a \emph{fixed} polynomial, such as
a unit structure $\yon\to u$, passes to the completion by composing with
$\eta$. The $\Sigma$- and $\Pi$-structures are different: their domains
$u\tri u$ and $u\upup u$ depend on $u$, and
$\Rezk(u)\tri\Rezk(u)$ has more positions than the image of $u\tri u$.

\section{Closure under a type former}

\begin{definition}
A \emph{dependent type former} (at level $\kappa$) is an operation
$F\colon\prod_{A:\Type_\kappa}(A\to\Type_\kappa)\to\Type_\kappa$. For a
polynomial $u=(U,\El)$ let $F[u]$ be the polynomial with positions $\ext{u}(U)$
and directions $F[u](a,b)=F(\El(a),\El\circ b)$. An \emph{$F$-structure} on $u$
is a cartesian lens $F[u]\to u$.
\end{definition}

Thus $\Sigma[u]=u\tri u$ and $\Pi[u]=u\upup u$. Another instance is
$W$-types, $F(A,B)=W_{x:A}B(x)$.

\begin{definition}
Let $u=(U,\El)$ and let $F$ be a type former.
\begin{enumerate}[label=(\alph*)]
\item $u$ is \emph{merely closed under $F$} if $F(\El(a),\El\circ b)\in\im(u)$
for all $a:U$ and $b\colon\El(a)\to U$.
\item \emph{The image of $u$ is closed under $F$} if
$F(\El(a),Y)\in\im(u)$ for all $a:U$ and all $Y\colon\El(a)\to\Type_\kappa$
such that $Y(x)\in\im(u)$ for every $x$.
\end{enumerate}
\end{definition}

An $F$-structure on $u$ makes $u$ merely closed under $F$, and (b) implies (a).

\begin{theorem}[Characterisation]\label{thm:char}
For every polynomial $u$ and type former $F$, the following propositions are
equivalent:
\begin{enumerate}[label=(\roman*)]
\item $\Rezk(u)$ has an $F$-structure;
\item the image of $u$ is closed under $F$.
\end{enumerate}
\end{theorem}
\begin{proof}
Both are propositions, (i) by Propositions~\ref{prop:subterminal}
and~\ref{prop:rezk}.

(ii)$\Rightarrow$(i). A position of $F[\Rezk(u)]$ is a pair $((X,t),Y)$ with
$Y\colon X\to\overline U$. Send it to the type
$F(X,\mathrm{pr}_1\circ Y)$, with the identity equivalence on directions; we
must show that this type lies in $\im(u)$. That is a proposition, so we may
assume $t=|a,e|$ with $e\colon\El(a)=X$, and by path induction on $e$ that
$X\equiv\El(a)$. Now apply (ii).

(i)$\Rightarrow$(ii). Given $a$, $Y$ and $h\colon\prod_x Y(x)\in\im(u)$, apply
the structure to the position
$\bigl((\El(a),|a,\mathsf{refl}|),\,\lambda x.(Y(x),h(x))\bigr)$. It returns
$(Z,s)$ with $s:Z\in\im(u)$ and an equivalence $Z\simeq F(\El(a),Y)$;
transport $s$ along the corresponding path.
\end{proof}

\begin{definition}\label{def:proj}
The \emph{fibres of $u$ are projective} if for all $a:U$ and
$Y\colon\El(a)\to\Type_\kappa$,
\[
  \Bigl(\prod_{x:\El(a)}Y(x)\in\im(u)\Bigr)\;\to\;
  \Bigl\lVert\prod_{x:\El(a)}\fib_\El(Y(x))\Bigr\rVert .
\]
\end{definition}

This is the instance of the axiom of choice for the type $\El(a)$ and the
family $x\mapsto\fib_\El(Y(x))$. It has a lens-theoretic reading:

\begin{lemma}\label{lem:etaproj}
The fibres of $u$ are projective if and only if every $\El(a)$ is projective
with respect to the surjection $\eta\colon U\to\overline U$: for every
$g\colon\El(a)\to\overline U$ there merely exists $b\colon\El(a)\to U$ with
$\eta\circ b=g$.
\end{lemma}
\begin{proof}
Given $g$, apply projectivity to $Y=\mathrm{pr}_1\circ g$. A section $s$ gives
$b=\mathrm{pr}_1\circ s$ with $\El(b(x))=\mathrm{pr}_1(g(x))$, hence
$\eta(b(x))=g(x)$ because the second components are propositions. Conversely,
given $Y$ and $h$ as in Definition~\ref{def:proj}, apply the lifting property
to $g(x)=(Y(x),h(x))$ and take first components of the resulting paths.
\end{proof}

\begin{theorem}[Sufficient condition]\label{thm:suff}
Let $u$ be a polynomial whose fibres are projective and let $F$ be a type
former. Then $\Rezk(u)$ has an $F$-structure if and only if $u$ is merely
closed under $F$. In particular, if $u$ has an $F$-structure and projective
fibres, then $\Rezk(u)$ has an $F$-structure.
\end{theorem}
\begin{proof}
One direction is Theorem~\ref{thm:char} together with (b)$\Rightarrow$(a).
Conversely suppose $u$ is merely closed under $F$, and let $a$, $Y$, $h$ be as
in (b). We prove the proposition $F(\El(a),Y)\in\im(u)$. By projectivity we
may assume given $s\colon\prod_{x}\fib_\El(Y(x))$. Put $b=\mathrm{pr}_1\circ s$;
then $\El(b(x))=Y(x)$ for all $x$, hence $F(\El(a),\El\circ b)=F(\El(a),Y)$ by
function extensionality, and the left-hand side lies in $\im(u)$ by mere
closure.
\end{proof}

\begin{corollary}\label{cor:finite}
\begin{enumerate}[label=(\roman*)]
\item The fibres of a univalent polynomial are projective.
\item If every fibre $\El(a)$ is a finite set, the fibres of $u$ are
projective. Hence if such a $u$ has an $F$-structure, so does $\Rezk(u)$.
\end{enumerate}
\end{corollary}
\begin{proof}
(i) Here $\fib_\El(Y(x))$ is a proposition, so the truncations can be removed
pointwise. (ii) Finite sets satisfy choice.
\end{proof}

\begin{example}\label{ex:list}
For $\List=(\mathbb N,\Fin)$ the equivalences
$\sum_{i:\Fin(n)}\Fin(f(i))\simeq\Fin(\sum_i f(i))$ and
$\prod_{i:\Fin(n)}\Fin(f(i))\simeq\Fin(\prod_i f(i))$ are $\Sigma$- and
$\Pi$-structures. By Corollary~\ref{cor:finite} the universe
$\Rezk(\List)$ of finite sets has $\Sigma$- and $\Pi$-structures, and these are
unique.
\end{example}

\section{Counterexamples}

Projectivity cannot simply be dropped from Theorem~\ref{thm:suff}. We use the
circle $\Sone$ with point $\base$ and the family $P(x)=(\base=x)$.

\begin{lemma}\label{lem:circle}
\begin{enumerate}[label=(\roman*)]
\item $\trunc{P(x)}$ for every $x:\Sone$.
\item $\neg\prod_{x:\Sone}P(x)$.
\item $\sum_{x:\Sone}P(x)$ is contractible.
\item Neither $\Sone$ nor $P(\base)=\Omega\Sone$ is contractible.
\end{enumerate}
\end{lemma}
\begin{proof}
(i) is connectedness of the circle, (iii) is contractibility of singletons,
(iv) holds because $\mathsf{loop}\neq\mathsf{refl}$, and a section as in (ii)
would contract $\Sone$ onto $\base$.
\end{proof}

\begin{theorem}\label{thm:ptd}
Let $\Ptd=\bigl(\sum_{X:\Type_0}X,\ \mathrm{pr}_1\bigr)$ be the polynomial of
pointed types.
\begin{enumerate}[label=(\roman*)]
\item $\Ptd$ has a unit structure, a $\Sigma$-structure and a
$\Pi$-structure.
\item $X\in\im(\Ptd)$ if and only if $\trunc{X}$; so $\Rezk(\Ptd)$ is the
universe of inhabited types.
\item $\Rezk(\Ptd)$ has no $\Pi$-structure.
\item The fibres of $\Ptd$ are not projective, but $\Rezk(\Ptd)$ has a
$\Sigma$-structure.
\end{enumerate}
\end{theorem}
\begin{proof}
(i) Point $\Unit$ by its element, $\sum_{x:A}B(x)$ by $(a_0,b(a_0))$ and
$\prod_{x:A}B(x)$ by $\lambda x.b(x)$, where $a_0$ and $b(x)$ are the given
points. (ii) is immediate. (iii) By Theorem~\ref{thm:char} a $\Pi$-structure
on $\Rezk(\Ptd)$ would make $\im(\Ptd)$ closed under $\Pi$. Apply this to the
position $(\Sone,\base)$ and the family $P$, whose values are inhabited by
Lemma~\ref{lem:circle}(i): we get $\trunc{\prod_x P(x)}$, contradicting
Lemma~\ref{lem:circle}(ii). (iv) Projectivity at $(\Sone,\base)$ and $P$ would
likewise give $\trunc{\prod_xP(x)}$. On the other hand inhabited types are
closed under $\Sigma$ over a pointed base, so $\im(\Ptd)$ is closed under
$\Sigma$ and Theorem~\ref{thm:char} applies.
\end{proof}

\begin{theorem}\label{thm:ptdnc}
Let $\PtdNC=\bigl(\sum_{X:\Type_0}X\times\neg\isContr(X),\ \mathrm{pr}_1\bigr)$
be the polynomial of pointed non-contractible types.
\begin{enumerate}[label=(\roman*)]
\item $\PtdNC$ has a $\Sigma$-structure.
\item $\Rezk(\PtdNC)$ has no $\Sigma$-structure.
\end{enumerate}
\end{theorem}
\begin{proof}
(i) Let $A$ be pointed and non-contractible and let $B(x)$ be pointed (by
$b(x)$) and non-contractible for each $x:A$. Then $\sum_xB(x)$ is pointed. If
it were contractible with centre $c$, then for every $x$ the path
$(x,b(x))=c$ would give $x=\mathrm{pr}_1(c)$, so $A$ would be contractible.
(ii) Otherwise $\im(\PtdNC)$ is closed under $\Sigma$ by
Theorem~\ref{thm:char}. Take the position $(\Sone,\base,-)$ and the family
$P$. Each $P(x)$ lies in $\im(\PtdNC)$: this is a proposition, so by
induction on the circle it suffices to treat $x\equiv\base$, where
$\Omega\Sone$ is pointed by $\mathsf{refl}$ and non-contractible. We conclude
that $\sum_xP(x)$ is merely equal to a non-contractible type, contradicting
Lemma~\ref{lem:circle}(iii).
\end{proof}

\begin{remark}
The two theorems are proved in HoTT with a circle; they do not rely on a model
in which choice fails for sets. The role of $\Sone$ can be played by any
pointed connected type that is not contractible. In
Theorem~\ref{thm:ptd}, the statement that $\Rezk(\Ptd)$ has a $\Pi$-structure
unfolds to: every family of inhabited types over an inhabited type merely has
a section. So for $\Ptd$ projectivity is also necessary for $\Pi$, while for
$\Sigma$ it is not.
\end{remark}

\section{Questions}

\begin{question}
Theorem~\ref{thm:char} is exact but refers to the completion. Is there a
condition on $u$ alone, weaker than projectivity of the fibres, that is
necessary and sufficient for $\Rezk(u)$ to inherit $\Sigma$-structures?
Theorem~\ref{thm:ptd}(iv) shows that projectivity is too strong.
\end{question}

\begin{question}
Does the statement ``$\Rezk(u)$ has a $\Pi$-structure for every polynomial $u$
with a $\Pi$-structure whose fibres are sets'' imply the axiom of choice for
sets?
\end{question}

\begin{question}
Identity types are not of the form $F(A,B)$ treated here. For which
polynomials does the completion inherit them, and how does this interact with
the higher coherences discussed in \cite{AberleSpivak}?
\end{question}

\end{document}